\documentclass[11pt]{amsart}
\usepackage[english]{babel}
\usepackage[utf8]{inputenc}
\usepackage{amsmath,amssymb,mathtools}
\usepackage{enumitem}
\usepackage{xcolor,tikz-cd}
\usepackage[colorlinks=true,linkcolor=blue,citecolor=blue,urlcolor=magenta,pagebackref=true]{hyperref}

\numberwithin{equation}{section}

\newtheorem{thm}{Theorem}[section]
\newtheorem{prop}[thm]{Proposition}
\newtheorem{lemma}[thm]{Lemma}
\newtheorem{cor}[thm]{Corollary}

\newtheorem{claim}[thm]{Claim}
\theoremstyle{definition}
\newtheorem{rmk}[thm]{Remark}

\newcommand{\Z}{\mathbb{Z}}
\newcommand{\Q}{\mathbb{Q}}

\newcommand{\F}{\mathbb{F}}

\newcommand{\rH}{\mathrm{H}}

\newcommand{\End}{\operatorname{End}}

\newcommand{\Tr}{\operatorname{Tr}}

\newcommand{\Sym}{\operatorname{Sym}}
\newcommand{\on}[1]{\operatorname{#1}}
\renewcommand{\phi}{\varphi}

\DeclareFontFamily{U}{wncy}{}
\DeclareFontShape{U}{wncy}{m}{n}{<->wncyr10}{}
\DeclareSymbolFont{mcy}{U}{wncy}{m}{n}
\DeclareMathSymbol{\Sh}{\mathord}{mcy}{"58}

\newcommand{\A}{\mathbb{A}}
\newcommand{\G}{\mathbb{G}}
\renewcommand{\P}{\mathbb{P}}
\newcommand{\Br}{\mathrm{Br}}
\newcommand{\CH}{\mathrm{CH}}
\newcommand{\Pic}{\mathrm{Pic}}
\DeclareMathOperator{\Gal}{Gal}
\newcommand{\T}{\mathcal{T}}
\newcommand{\bK}{\overline{K}}
\newcommand{\bkappa}{\overline{\kappa}}
\newcommand{\red}{\on{red}}
\newcommand{\ord}{\on{ord}}
\newcommand{\disc}{\on{disc}}
\newcommand{\divi}{\on{div}}

\title[Stably irrational universal torsors]{Stably irrational universal torsors over geometrically rational surfaces}
\author[F. Scavia]{Federico Scavia}
\address{CNRS, Institut Galil\'{e}e, Universit\'{e} Sorbonne Paris Nord,
  99 avenue Jean-Baptiste Cl\'{e}ment, 93430 Villetaneuse, France}
\email{scavia@math.univ-paris13.fr}

\author[Yu. Tschinkel]{Yuri Tschinkel}
\address{
  Courant Institute,
  251 Mercer Street,
  New York, NY 10012, USA}
\address{Simons Foundation\\
160 Fifth Avenue\\
New York, NY 10010\\
USA}
\email{tschinkel@cims.nyu.edu}

\author[Zh. Zhang]{Zhijia Zhang}

\address{
Department of Mathematics, Columbia University, New York, NY 10027, USA
}

\email{zhang.zhijia@columbia.edu}

\date{December 31, 2026}

\begin{document}

\begin{abstract}
Over any finitely generated extension $k$ of $\Q$, we construct relatively minimal conic bundles over $\mathbb P^1$  with $n\geq6$ singular geometric fibers admitting
universal torsors with $k$-rational points and third unramified cohomology modulo constants of $2$-rank at least $n-5$. We also exhibit $k$-unirational conic bundle surfaces $X$ for which 
the map $X(k)/R\to\CH_0(X)$ has 
infinite fibers.
Finally, we construct non-retract-rational universal torsors with rational points over del Pezzo surfaces of degrees two and one, of Picard rank one.
\end{abstract}

\maketitle
\enlargethispage{3pt}

\section{Introduction}\label{sec:intro}

Let $X$ be a smooth projective geometrically rational surface over a field $k$ of characteristic zero. In 1977, in connection with their work on descent on rational varieties, Colliot-Thélène and Sansuc asked whether every universal torsor over $X$ with a $k$-point is $k$-rational, see \cite[Section~V]{CTS80}, \cite[Section~2.8]{CTS87}, and \cite[Question~2]{CT18}. In \cite[Section~2.8]{CTS87}, they also considered the weaker hypothesis that such torsors are stably $k$-rational (see also \cite{CT92} and \cite[Problème~5.2]{CT23}). An affirmative answer would have strong consequences for the structure of the set of rational points of geometrically rational surfaces.

Following Manin \cite{Man86}, we let $R$ be the equivalence relation on the set of $k$-rational points $X(k)$ generated by pairs $(f(0),f(\infty))$, where $f\colon\P^1_k\to X$ is a morphism. We denote by $X(k)/R$ the set of $R$-equivalence classes. There is a well-defined map
\begin{equation}\label{eq:ch}
 X(k)/R\longrightarrow\CH_0(X),\qquad x\longmapsto [x],
\end{equation}
to the Chow group of zero-cycles on $X$. Colliot-Thélène and Sansuc showed that if all universal torsors over $X$ with a $k$-point are stably $k$-rational, then \eqref{eq:ch} is injective \cite[Proposition~2.8.12]{CTS87} and, if $k$ is finitely generated over $\Q$, the set $X(k)/R$ is finite \cite[Proposition~2.8.13]{CTS87}. More precisely, in the latter case, there exist smooth $k$-rational varieties $Y_1,\dots,Y_r$ and morphisms $f_i\colon Y_i\to X$ such that
\begin{equation} \label{eqn:para}
 X(k)=\bigcup_{i=1}^r f_i(Y_i(k)).
\end{equation}
The question of Colliot-Thélène and Sansuc has a positive answer for smooth projective compactifications of tori and for generalized Châ\-te\-let surfaces with defining polynomial of degree $3$ or $4$ (see \cite[Section~2.8]{CTS87}), for relatively minimal conic bundles with four singular geometric fibers \cite[Theorem~1]{CTSk87}, and for smooth quartic del Pezzo surfaces \cite[Theorem~1.1]{TZ26}. Recall that, in the presence of rational points, the latter are birational to conic bundles with five singular geometric fibers. 
Already these special cases
allowed the construction of stably rational but nonrational varieties over closed and nonclosed fields, in  
\cite{BCTSSD85} and \cite{TZ26}. 

Counterexamples to stable rationality of universal torsors were already known, for geometrically rational threefolds \cite[Remarque~2.8.18]{CTS87}, but the question for surfaces remained open. Motivated by this question, Cao studied the third unramified cohomology group
of smooth compactifications of universal torsors over geometrically rational surfaces \cite{Cao18}. In particular, he proved that for surfaces birational to
$$
y_1^2-ay_2^2=P(z
), \quad a\in k^\times,
$$ 
with $P$ a separable polynomial of arbitrary degree, this group is reduced to the constant part \cite[Théorème~5.1]{Cao18}. More recently, Kanevsky, Salazar and Harvey \cite[Section~1]{KSH26} proposed obtaining a counterexample to the injectivity of \eqref{eq:ch} by studying $R$-equivalence on cubic surfaces with good reduction over $p$-adic fields.

In this paper, we construct the first examples of smooth projective geometrically rational surfaces admitting universal torsors which have a rational point but are not retract rational. 

\begin{thm}\label{thm:families}
Let $k$ be a finitely generated extension of $\Q$. For every integer $n\geq6$, there are
infinitely many relatively minimal conic bundles 
$$
\pi\colon X\to\P^1_k,
$$
which are
pairwise nonisomorphic as conic bundles over $\overline k$. Each 
has $n$ singular geometric fibers, and a rational
point $O$ over infinity, such that the universal torsor $\T\to X$ trivial over $O$
has dimension $n+4$ and there is an injective homomorphism
\begin{align}
    \label{eqn:H3nrT}
    (\Z/2\Z)^{n-5}\hookrightarrow
  \rH^3_{\mathrm{nr}}(k(\T)/k,\Q/\Z(2))\big/\rH^3(k,\Q/\Z(2)).
\end{align}
In particular, $\T$ has a $k$-rational point and is not retract
$k$-rational.
\end{thm}
Note that the right side of~\eqref{eqn:H3nrT} is finite by \cite{Cao18cell}. 
Recall that, over a field $k$ of characteristic different from $2$,
a conic bundle over $\P^1_k$ is geometrically rational, and 
 is $k$-unirational if 
it has at most seven singular geometric
fibers and a $k$-point, by a theorem of
Kollár and Mella \cite[Corollary~8]{KM17}.
Thus the surfaces in Theorem~\ref{thm:families} are $k$-unirational when $n=6,7$.

Over function fields, we also obtain counterexamples to the injectivity of \eqref{eq:ch}. 
Concretely, let $s,t$ be algebraically independent variables over $\Q$, $k=\Q(s,t)$, and set
\begin{equation*}
     Q(z)\coloneqq z^2+z-1,\, G_1(z)\coloneqq Q(z)^2-z^2(1+tz/s),\, G_2(z)\coloneqq G_1(z)+tz^3.
\end{equation*}
Consider the conic bundle $\pi\colon X\to\P^1_k$, with eight singular geometric fibers, 
given by
\begin{equation}\label{eq:surface}
 y_0^2=G_1(z)y_1^2+sG_2(z)y_2^2,
\end{equation}
where on the other affine chart of $\P^1_k$ we let $w\coloneqq 1/z$ and $y_0'\coloneqq w^2y_0$.
Let $O\in X(k)$ be given by $[y_0':y_1:y_2]=[1:1:0]$ over $w=0$.

\begin{thm}\label{thm:surface}
The surface $X$ is smooth, projective, and unirational over $k=\Q(s,t)$. The fiber of $X(k)/R\to\CH_0(X)$ 
over $[O]$ is infinite. In particular, the universal torsor $\T\to X$ trivial over $O$ is not retract $k$-rational.
\end{thm}

Theorem~\ref{thm:surface} also shows that universal torsors do not parametrize $R$-equivalence classes on $X(k)$, answering a question recorded in \cite[Section 2.3]{Pir12}.
Recall that Kollár \cite[Section~5]{Kol04} constructed smooth unirational quartic hypersurfaces of every dimension at least $5$ over $\Q(t)$ with infinitely many $R$-equivalence classes. Theorem~\ref{thm:surface} shows that this phenomenon already occurs for surfaces. Over local fields, the set of $R$-equivalence classes of rational points of a smooth projective rationally connected variety is finite, by \cite[Corollary~1.5]{Kol99}, and the analogous question over number fields remains open (see \cite[Section~4.1]{Wit22}).
The Zariski dense set $X(k)$ does not admit a finite collection of parametrizations as 
in \eqref{eqn:para}, since the image of the set of rational points of a smooth $k$-rational variety under a morphism to $X$ is contained in a single $R$-equivalence class \cite[Remarque~2.8.6]{CTS87}.

We also obtain counterexamples to the question of Colliot-Thélène and Sansuc over $\Q(t)$. For every odd prime $p$, let $X_p\to \P^1_{\Q(t)}$ be the conic bundle obtained by setting $s=p$ in \eqref{eq:surface}, 
and $O_p$ the specialization of $O$ in $X_p$. 

\begin{thm}\label{thm:mixed}
For every odd prime $p$, $X_p$ is unirational over $\Q(t)$. 
The universal torsor over $X_p$ trivial over $O_p$ is not retract rational over 
$k=\Q(t)$ or $\Q_p(t)$.
Moreover, for every positive integer $N$ and every sufficiently large prime $p$, the fiber of
\[
 X_p(k)/R\longrightarrow\CH_0((X_p)_k)
\]
over $[O_p]$ has at least $N$ elements for $k=\Q(t)$ or $\Q_p(t)$.
\end{thm}


Let $k=\Q(s,t)$, or alternatively, $\Q(s)$ or $\Q_7(s)$, where in the latter two cases we set $t=7$. Consider  
$$
X\subset\P^1_k\times\P^2_k,
$$ 
given on the standard affine chart of $\mathbb P^1_k$
with coordinate $z$ by
\begin{equation}
 (tz^2-1)y_0^2-(tz^2-4)y_1^2+s(t(z-1)^2-9)y_2^2=0,
\end{equation}
which is a smooth del Pezzo surface of degree two and Picard rank two. The first projection is a conic bundle with six singular geometric fibers. Let $O\coloneqq(0,[2:1:0])\in X(k)$, 
by \cite[Corollary~8]{KM17}, $X$ is $k$-unirational. 
Let $\T\to X$ be the universal torsor trivial over $O$ and $\mathcal T^c$ a smooth projective compactification of $\T$.

\begin{thm}
\label{thm:dp2}
There exist $O',O'' \in \T(k)$ over $O$ such that $[O'']-[O']$ has order two in $\CH_0(\mathcal T^c)$. In particular, $\T$ is not retract $k$-rational.
\end{thm}

\begin{cor}
\label{coro:1-2}
There exist del Pezzo surfaces $X$ of degree two and one, of Picard rank one, over $k=\Q(s)$, and universal torsors $\mathcal T$ over $X$ with $\mathcal T(k)\neq \emptyset$ which are not retract $k$-rational. 
\end{cor}




Although Theorem~\ref{thm:families} gives a negative answer to the question of Colliot-Thélène and Sansuc already over $\Q$, our examples do not settle the question of the injectivity of \eqref{eq:ch} over number fields.

\subsection*{Notation}
For a field $F$, we let $\overline F$ be a fixed algebraic closure of $F$.
For $F$ of characteristic different from $2$ and $a,b\in F^\times$, we denote by 
$$
(a,b)\in\Br(F)
$$ 
the class of the
quaternion algebra with parameters $a$ and $b$. For $a,b\in F^\times$
such that $a+b\neq 0$, the Steinberg relation $(u,1-u)=0$, with 
$u=a/(a+b)$, gives
\begin{equation}\label{eq:steinberg}
  (a,b)=(a+b,-ab),\quad \text{ in } \Br(F).
\end{equation}
For $a,b,c\in F^\times$, we denote by 
$$
(a,b,c)\in \rH^3(F,\Z/2\Z)  
$$
the cup product of their Kummer classes. We use the same notation for its image in $\rH^3(F,\Q/\Z(2))$; here we identify $\mu_2^{\otimes j}$ with $\Z/2\Z$, for all $j\in \Z$.

Let $\nu$ be a valuation of $F$. We denote again by $\nu$
the \emph{Gauss valuation} on $F(t_1,\dots,t_n)$ extending $\nu$,
defined on nonzero polynomials by
\[
 \nu\Bigl(\sum_I a_I t^I\Bigr)=\min_{a_I\neq0}\nu(a_I).
\]

An $F$-variety $X$ is a separated $F$-scheme of finite type, 
we write $\overline X\coloneqq X_{\overline F}$.

\subsection*{AI disclosure}
The proofs have been generated by ChatGPT-6.3 Astra. 
The authors used ChatGPT-6.3 Astra and Claude Fable 5.2 for rewriting the proofs, improving the exposition, proofreading, and providing a LEAN verification, available in \cite{STZ-supp}. The authors are responsible for the correctness of the paper.

\section{Conic bundles}\label{sec:growth}

Let $k$ be a field of characteristic zero and $\pi\colon X\to\P^1_k$ a conic bundle, with $X$ smooth projective, and reduced discriminant divisor $\mathfrak d$ of degree $n$. Suppose that $\pi$ is relatively minimal, i.e., the fiber over each closed point of $\mathfrak d$ is nonsplit.  We have $$
\on{rk}\Pic(X)=2\quad \text{and}\quad
\on{rk}\Pic(\overline X)=n+2.
$$ 

We recall the description of universal torsors over $X$,
due to Colliot-Thélène and Sansuc \cite[Section~2.6]{CTS87}. 
Choose affine coordinates $z,w$ on the two standard charts of $\P^1_k$
with $z=1/w$ on their overlap and with $z=0$ and $w=0$ outside $\mathfrak d$.
Set
\[
 U\coloneqq\P^1_k\setminus(\mathfrak d\cup\{z=0\}).
\]
We use $w$ as the coordinate on $U$. For each closed point $b\in\mathfrak d$,
we also write $b$ for its $z$-coordinate in $k(b)^\times$, so that its
$w$-coordinate is $1/b$. Denote by $L_b/k(b)$ the quadratic extension
splitting the fiber over $b$, by $N_b$ the corresponding norm, and by
\[
 \mathrm{Res}_{L_b/k}(\A^1_{L_b})\simeq\A_k^{2[k(b):k]}
\]
the corresponding Weil restriction of scalars. Consider
$$
W^\circ\subset \mathbb A^2_k\times\prod_{b\in\mathfrak d} \mathrm{Res}_{L_b/k}(\mathbb A^1_{L_b})\simeq \mathbb A_k^{2+2n},
$$
given by
\[
 N_b(Z_b)=u-bv\quad(b\in\mathfrak d),\qquad u\neq0,\qquad v/u\in U,
\]
where $u,v$ are the coordinates on $\A^2_k$ and $Z_b$ is the
$L_b$-valued coordinate on the corresponding Weil restriction.
We view $W^\circ$ as a $U$-scheme via
\[
 W^\circ\longrightarrow U,\qquad (u,v,(Z_b)_b)\longmapsto w=v/u.
\]


\begin{lemma}\label{lem:conic-bundles}
Let $\T\to X$ be a universal torsor
trivial over a point $O\in X(k)$ lying above $w=0$. Over $X_U\coloneqq\pi^{-1}(U)$,
the torsor $\T$ is a $\G_m$-torsor over $X_U\times_U W^\circ$.
Moreover, $\T$ is $k$-birational to $W^\circ\times\A^2_k$.
\end{lemma}
\begin{proof}
Let \(\mathcal T_0\) be the quotient of \(\mathcal T\) by the copy of \(\mathbb G_m\) in \cite[(2.6.1)]{CTS87}. By \cite[(2.6.6)--(2.6.8)]{CTS87}, over $X_U$ the torsor
$\T_0$ is the pullback by $\pi$ of the $U$-variety
\[
 W_\alpha\subset U\times\G_m\times
 \prod_{b\in\mathfrak d}\mathrm{Res}_{L_b/k}(\A^1_{L_b})
\]
given by
\[
 N_b(Y_b)=\alpha_b\tau(w-1/b)\qquad(b\in\mathfrak d),
\]
where 
\begin{itemize} 
\item 
$w$ and $\tau$ are the coordinates on $U$ and $\G_m$,
respectively,
\item $Y_b$ is the $L_b$-valued coordinate on
$\mathrm{Res}_{L_b/k}(\A^1_{L_b})$, and 
\item $\alpha_b\in k(b)^\times$
are constants depending on $\T_0$.
\end{itemize}
Let $(0,\tau_0,(y_b^0)_{b\in\mathfrak d})$ be the image of a $k$-point of
$\T$ above $O$. Since $$
N_b(y_b^0)=-\alpha_b\tau_0/b,
$$
the change of variables
\[
 Z_b:=Y_b/y_b^0,\qquad u:=\tau/\tau_0,\qquad v:=wu
\]
gives
\[
 N_b(Z_b)=\frac{\alpha_b\tau(w-1/b)}{-\alpha_b\tau_0/b}
         =u(1-bw)=u-bv.
\]
The chosen point maps to $u=1$, $v=0$ and $Z_b=1$, for all $b$.
Thus, 
$$
\T_0|_{X_U}\simeq X_U\times_U W^\circ.
$$
Since $\T_0$ has a $k$-point over a smooth fiber of $\pi$,
it is $k$-birational to $W^\circ\times\P^1_k$, by the proof of
\cite[Théorème~2.6.4(ii), case~(d), p.~440]{CTS87}.
The $\G_m$-torsor $\T\to\T_0$ is generically trivial, by
Hilbert's Theorem~90.
\end{proof}

We turn to the proof of Theorem~\ref{thm:families}. Let $k$ be a
finitely generated extension of $\Q$, fix $n\geq6$ and set $m\coloneqq n-4$.
Let $\epsilon\in\{0,1\}$ be such that $m\equiv\epsilon\bmod 2$.

By \cite[Corollary~7.7.6]{Poo17}, we may choose a prime
$p>4m$ and an embedding $k(\sqrt{-1})\hookrightarrow\Q_p$. Thus
$p\equiv1\bmod4$, and we may choose integers $a,c$ such that $a$ is a
nonsquare modulo $p$ and $v_p(1+c^2)=1$.
Set
\[
 \delta\coloneqq a(1+c^2),\qquad q_1(z)\coloneqq z^2-a,\qquad q_2(z)\coloneqq q_1(z)+\delta=z^2+ac^2.
\]
Since $\overline q_1=\overline q_2$ is irreducible over $\F_p$, we may
choose roots $\lambda_1,\lambda_2\in\overline{\Q}_p$ of $q_1,q_2$, respectively, with
$\bar \lambda_1=\bar \lambda_2\in\mathbb F_{p^2}$. Thus $\Q_p(\lambda_1)=\Q_p(\lambda_2)$ is an unramified quadratic extension of $\Q_p$.

For $\beta\in\Q^\times$ with $v_p(\beta)=0$, put
$\sigma\coloneqq\beta^2-ac^2/(4\beta^2)$. We have 
\[
 (z-2\beta^2)^2-q_2(z)=4\beta^2(\sigma-z)\quad\text{in $\Q[z]$.}
\]
Specializing at $z=\sigma$ and $z=\lambda_1$, respectively, we obtain
\begin{equation}\label{eq:families-identity1}
 q_2(\sigma)\in\Q^{\times2},\qquad
 \sigma-\lambda_1=N_{\Q(\lambda_1,\sqrt \delta)/\Q(\lambda_1)}
 \left(\frac{\lambda_1-2\beta^2+\sqrt \delta}{2\beta}\right).
\end{equation}
Note that $0\ne\bar{\sigma}\in\mathbb F_p$ since $\bar{\sigma}=\bar{\beta}^2+\bar a/(4\bar{\beta}^2)$ and $-\bar a$ is a nonsquare. As $\bar{\beta}$ varies in $\F_p^\times$, we obtain at least
$(p-1)/4$ distinct reductions of the corresponding $\sigma$. We may therefore choose a set $\Sigma$ of cardinality $m$
consisting of such $\sigma$ with pairwise distinct reductions.
Put 
$$
h(z)\coloneqq\prod_{\sigma\in\Sigma}(z-\sigma) \quad \text{ and }\quad   \Lambda\coloneqq \Sigma\cup\{\pm \lambda_1,\pm \lambda_2\}.
$$
Consider the conic over $k(z)$ in variables $x_1,x_2,x_3$
given by
\begin{equation}\label{eq:many}
 z^\epsilon x_1^2+2acx_1x_3-az^{2-\epsilon}x_3^2=q_1(z)h(z) x_2^2,
\end{equation}
with Brauer class
\[
(aq_2(z),z^\epsilon q_1(z)h(z))\in\Br(k(z))[2].
\]

\begin{claim}\label{clm:families-bundle}
The conic~\eqref{eq:many} extends to a smooth projective relatively
minimal conic bundle $\pi\colon X\to\P^1_k$ with a smooth split fiber at
$w=0$ and $n$ singular geometric fibers, one over each $z=\lambda$
with $\lambda\in\Lambda$. The splitting field of the fiber over $z=\lambda$ is
$k(\lambda)(\sqrt{d_\lambda})$, where
\[
 d_\sigma\coloneqq a\quad(\sigma\in\Sigma),\qquad d_{\pm \lambda_1}\coloneqq \delta,\qquad
 d_{\pm \lambda_2}\coloneqq(\pm \lambda_2)^\epsilon q_1(\pm \lambda_2)h(\pm \lambda_2).
\]
We have $v_p(d_{\pm \lambda_2})=v_p(\delta)=1$.
\end{claim}

\begin{proof}
Equation~\eqref{eq:many} defines a conic bundle on the $z$-chart of $\P^1_k$.
On the overlap with the $w$-chart, where $z=1/w$, set
\[
 x_1'=w^{(m+2-\epsilon)/2}x_1,\qquad x_3'=w^{(m+\epsilon)/2}x_3,
\]
leaving $x_2$ unchanged. Multiplying~\eqref{eq:many} by $w^{m+2}$, gives
the equation on the $w$-chart
\[
 x_1'^2+2acw x_1'x_3'-ax_3'^2=w^{m+2}(q_1h)(1/w)x_2^2.
\]
Since $q_1h$ is monic of degree $m+2$, the fiber at $w=0$ is the smooth
split conic $x_1'^2-ax_3'^2=x_2^2$.
The determinant of the form in~\eqref{eq:many} is $aq_1q_2h$, which has
$n$ simple roots. It follows that $X$ is smooth.

Since $0\notin\Lambda$, the change of coordinates $\tilde x_1=z^\epsilon x_1+acx_3$ is invertible near every singular fiber. Multiplying~\eqref{eq:many} by $z^\epsilon$ and completing the square, we obtain
\[
\tilde x_1^2=z^\epsilon q_1(z)h(z)x_2^2+aq_2(z)x_3^2.
\]
For $\lambda\in\Sigma\cup\{\pm \lambda_1\}$, the fiber over $\lambda$ is given by 
$$
\tilde x_1^2=aq_2(\lambda)x_3^2.$$ 
The asserted splitting fields follow from $q_2(\sigma)\in\Q^{\times 2}$ for $\sigma\in\Sigma$ by~\eqref{eq:families-identity1}, and from $q_2(\pm \lambda_1)=\delta$ and $a=\lambda_1^2$. For $\lambda=\pm \lambda_2$, the fiber is given by 
$$
\tilde x_1^2=\lambda^\epsilon q_1(\lambda)h(\lambda)x_2^2,
$$
which yields the asserted splitting field. Since $q_1(\pm \lambda_2)=-\delta$ and both $\lambda_2$ and $h(\pm \lambda_2)$ are $p$-adic units, we have $v_p(d_{\pm \lambda_2})=v_p(\delta)=1$. As $a$ is a nonsquare modulo $p$ and $d_{\pm \lambda_1}$ and $d_{\pm \lambda_2}$ have odd valuation in the unramified quadratic extension $\Q_p(\lambda_1)=\Q_p(\lambda_2)$, every singular fiber remains nonsplit after base change to $\Q_p$. Thus $X$ is relatively minimal.
\end{proof}

Keeping $a,c$ and all but one element of $\Sigma$ fixed, and varying the corresponding $\beta\in\Q^\times\cap\Z_p^\times$ within its residue class modulo $p$, we obtain infinitely many distinct $\Lambda$ containing the  fixed $\pm \lambda_1,\pm \lambda_2$. For any distinct  $b_1,b_2,b_3\in\P^1(\overline k)$, there are at most $n(n-1)(n-2)$ elements $g\in\on{PGL}_2(\overline k)$ such that $b_1,b_2,b_3\in g(\Lambda)$. Thus, infinitely many of the $\Lambda$ lie in distinct $\on{PGL}_2(\overline k)$-orbits. Hence, by Claim~\ref{clm:families-bundle}, there are infinitely many such $X$, pairwise nonisomorphic as conic bundles over $\overline k$.

Fix one such $X$ and an $O\in X(k)$ over $w=0$. Let $\T\to X$
be the universal torsor trivial over $O$. Let 
$$
B:=\A^2_k\setminus \{\prod_{\lambda\in\Lambda}(u-\lambda v)=0\}. 
$$ 
Consider the $k$-variety
\[
 W\subset B\times
 \prod_{\lambda\in\Sigma\cup\{\lambda_1,\lambda_2\}}
 \mathrm{Res}_{k(\lambda)/k}
 (\A^2_{k(\lambda)})
\]
given by
\begin{equation}\label{eq:extendednorm}
 U_\lambda^2-d_\lambda V_\lambda^2=u-\lambda v
 \qquad(\lambda\in\Sigma\cup\{\lambda_1,\lambda_2\}),
\end{equation}
where $U_\lambda,V_\lambda$ are the corresponding
$k(\lambda)$-valued coordinates.
In particular, for $\lambda=\lambda_1,\lambda_2$ the coordinates $U_\lambda,V_\lambda$ take values in
$k(\lambda)$ and we expand the equation in the basis $1,\lambda$; for $\lambda\in\Sigma$ we have $\lambda\in k$.
Factoring the norm forms identifies $\overline W$ with the product of
an open subset of $\A^2_{\bar k}$ and $\G_m^n$.

\begin{claim}\label{lem:torsor-norms}
The universal torsor $\T$ has dimension $n+4$ and is $k$-birational
to $W\times\A^2_k$.
\end{claim}

\begin{proof}
The closed points of $\mathfrak d$ have $z$-coordinates
$\lambda\in\Sigma\cup\{\lambda_1,\lambda_2\}$. For $b=\lambda$, write
$Z_b=U_\lambda+\sqrt{d_\lambda}V_\lambda$.
Then $N_b(Z_b)=u-bv$ is precisely~\eqref{eq:extendednorm}.
For $u\neq0$, the condition $(u,v)\in B$ is equivalent to $w=v/u\in U$.
Thus $W^\circ=W\cap\{u\neq0\}$, and the claim follows from
Lemma~\ref{lem:conic-bundles}.
\end{proof}

For $\sigma\in\Sigma$ put
\[
 \xi_\sigma\coloneqq(\delta,v,u-\sigma v)\in \rH^3(k(W),\Q/\Z(2)).
\]

\begin{claim}\label{lem:unramified-pairs}
For distinct $\sigma,\sigma'\in\Sigma$ the class $\xi_\sigma+\xi_{\sigma'}$ is unramified over $k$.
\end{claim}

\begin{proof}
Since $(\delta,\sigma-\lambda_1)=0$ in $\Br(k(\lambda_1))$ by~\eqref{eq:families-identity1}, the Steinberg
relation~\eqref{eq:steinberg} gives over $k(W)(\lambda_1)$
\[
 \xi_\sigma=(\delta,(\sigma-\lambda_1)v,u-\sigma v)=(\delta,u-\lambda_1v,-(\sigma-\lambda_1)v(u-\sigma v))=0
\]
by~\eqref{eq:extendednorm}. The same holds for $\xi_{\sigma'}$.

Let $\nu$ be a discrete valuation of $k(W)$ trivial on $k$ and
let $K$ be the henselization of $k(W)$ at $\nu$. If $a$ is a
square in $K$, then both symbols $\xi_\sigma$ and $\xi_{\sigma'}$ vanish over $K$. Otherwise, $K(\lambda_1)/K$ is an
unramified quadratic extension, so $\nu(u-\sigma v)$ and $\nu(u-\sigma' v)$ are even
by~\eqref{eq:extendednorm}. If $\nu(v)$ is even, both symbols
are unramified. If $\nu(v)$ is odd, then
$$
(u-\sigma v)-(u-\sigma' v)=(\sigma'-\sigma)v
$$ 
also has odd valuation. It follows that 
$$
\nu(u-\sigma v)=\nu(u-\sigma' v)
$$ 
since otherwise $$
\nu((\sigma'-\sigma)v)=\min(\nu(u-\sigma v),\nu(u-\sigma' v))
$$
is even.
 Similarly, the ultrametric inequality implies that 
 $$
 \nu(u-\sigma v),\nu(u-\sigma' v)<\nu(v).
 $$
Observe that 
$$
\frac{u-\sigma v}{u-\sigma' v}=1+\frac{(\sigma'-\sigma)v}{u-\sigma' v}\quad \text{and}\quad \nu\left(\frac{(\sigma'-\sigma)v}{u-\sigma' v}\right)>0.
$$
 Thus
$(u-\sigma v)/(u-\sigma' v)$ reduces to $1$ and is a square in $K$ by Hensel's lemma, which implies that 
$\xi_\sigma+\xi_{\sigma'}=0$ over $K$.
\end{proof}

\begin{claim}\label{clm:families-independent}
The classes $\xi_\sigma$, $\sigma\in\Sigma$, are $\F_2$-linearly independent modulo constant classes in $\rH^3(k(W),\Q/\Z(2))$.
\end{claim}

\begin{proof}
It suffices to prove the assertion over $\Q_p$. Let $\mathcal B\subset\A^2_{\Z_p}$ be the open subscheme on which $\prod_{\lambda\in\Lambda}(u-\lambda v)$ is invertible, let $\mathcal W$ be the model of $W_{\Q_p}$ over $\mathcal B$ defined by~\eqref{eq:extendednorm}, using the integral bases $1,\lambda_i$ of $\Z_p[\lambda_i]$ for $i=1,2$, and let $\mathcal W_{\F_p}$ be its special fiber.
By Claim~\ref{clm:families-bundle}, we have $v_p(d_{\lambda_1})=v_p(d_{\lambda_2})=1$. Reducing~\eqref{eq:extendednorm} for $\lambda=\lambda_1,\lambda_2$ modulo $p$ and using $\bar \lambda_1=\bar \lambda_2$, we obtain
\[
U_{\lambda_1}^2=U_{\lambda_2}^2=u-\bar \lambda_1v
\quad \text{ in } \quad \Gamma(\mathcal W_{\F_p},\mathcal O_{\mathcal W_{\F_p}})\otimes_{\F_p}\F_{p^2}. 
\]
The differentials of these equations with respect to $U_{\lambda_1},U_{\lambda_2}$ are given by multiplication by $2U_{\lambda_1},2U_{\lambda_2}$, respectively, which are invertible since $u-\bar \lambda_1v$ is invertible. For each $\sigma\in\Sigma$, the corresponding equation on the special fiber is
\[
U_\sigma^2-\bar aV_\sigma^2=u-\bar{\sigma} v,
\]
which defines a smooth affine conic over each point of the special fiber of $\mathcal B$, since $\bar a$ and $u-\bar{\sigma} v$ are invertible. Thus, $\mathcal W\to\mathcal B$ is smooth along the special fiber, and so is $\mathcal W\to\operatorname{Spec}\Z_p$.

The locus $\{U_{\lambda_1}=U_{\lambda_2}\}\cap \mathcal W_{\F_p}$  is open and closed in $\mathcal W_{\F_p}$: indeed, the identity $(U_{\lambda_1}-U_{\lambda_2})(U_{\lambda_1}+U_{\lambda_2})=0$ shows that it coincides with the locus where $U_{\lambda_1}+U_{\lambda_2}$ is invertible. Writing $U_{\lambda_1}=U_{\lambda_2}=x+\bar \lambda_1y$ and comparing coefficients in the basis $1,\bar \lambda_1$ of $\F_{p^2}$ over $\F_p$, we obtain
\[
u=x^2+\bar a y^2,\qquad v=-2xy.
\]
Geometrically, the locus $\{U_{\lambda_1}=U_{\lambda_2}\}\cap \mathcal W_{\F_p}$ is isomorphic to the product of an open subset of \(\mathbb A^2\) with \(\mathbb A^4\times\mathbb G_m^m\). In particular, it is an irreducible component of \(\mathcal W_{\mathbb F_p}\)
On the open subset where $y\neq0$, put $\zeta\coloneqq x/y$. The remaining norm equations become
\[
(U_\sigma/y)^2-\bar a(V_\sigma/y)^2=h_\sigma,\qquad h_\sigma\coloneqq \zeta^2+2\bar{\sigma} \zeta+\bar a\qquad(\sigma\in\Sigma).
\]
Since the product of these conics over $\F_p(\zeta)$ is geometrically integral, and $y$ and the  coordinates of $V_{\lambda_1},V_{\lambda_2}$ are free parameters, the function field $\kappa$ of $\{U_{\lambda_1}=U_{\lambda_2}\}\cap \mathcal W_{\F_p}$ is purely transcendental over the function field of this product. By smoothness, the generic point of this component defines a discrete valuation $\nu$ of $\Q_p(W)$ with uniformizer $p$.

Since the images of $v$ and $u-\sigma v$ in  $\kappa$
are $-2\zeta y^2$ and $y^2h_\sigma$, respectively, and $v_p(\delta)=1$, we have
\[
\partial_\nu(\xi_\sigma)=(-2\zeta,h_\sigma)\in \Br(\kappa)[2].
\]
Applying Amitsur's theorem \cite[Theorem~5.4.1]{GS06} to the conics and using the injectivity of restriction on Brauer groups under purely transcendental extensions, we obtain
\[
\ker\bigl(\Br(\F_p(\zeta))\to\Br(\kappa)\bigr)=\langle(\bar a,h_\sigma):\sigma\in\Sigma\rangle.
\]
For each $\sigma\in\Sigma$, let $\beta$ be a parameter giving
$\sigma=\beta^2-ac^2/(4\beta^2)$. Then
\[
h_\sigma=(\zeta+2\bar{\beta}^2)(\zeta+\bar a/(2\bar{\beta}^2))\quad \text{in $\F_p[\zeta]$}
\]
since by definition, \(v_p(1+c^2)=1\) and thus $\bar c^2=-1\in\F_p.$
The two roots of $h_\sigma$ are distinct since $\bar a$ is a nonsquare, and $h_\sigma$ are pairwise coprime since 
$$
h_\sigma-h_{\sigma'}=2(\bar{\sigma}-\overline{\sigma'})\zeta\ne 0,\, \quad \forall  \sigma'\in\Sigma\setminus\{\sigma\}, 
$$
and $h_\sigma(0)=\bar a\neq 0$.
Let 
$$
\rho_\sigma\colon\Br(\F_p(\zeta))[2]\to\F_p^\times/\F_p^{\times2}
$$
be the sum of the residues at the two roots of $h_\sigma$. Then $\ker(\rho_\sigma)$ contains $(\bar a,h_{\sigma'})$ for every $\sigma'\in\Sigma$ and $(-2\zeta,h_{\sigma'})$ for every $\sigma'\neq \sigma$. On the other hand, 
$$
\rho_\sigma((-2\zeta,h_\sigma))=[\bar a]\neq0.
$$
Thus  $\partial_\nu(\xi_\sigma)$ are $\F_2$-linearly independent in $\Br(\kappa)[2]$.
By cohomological dimension, 
$\rH^3(\Q_p,\Q/\Z(2))=0$, and thus  $\xi_\sigma$ are linearly independent modulo constant classes.
\end{proof}

\begin{proof}[Proof of Theorem~\ref{thm:families}]
Fix $\sigma_0\in\Sigma$. By Claims~\ref{lem:unramified-pairs}
and~\ref{clm:families-independent}, the $m-1=n-5$ classes
$\xi_{\sigma_0}+\xi_\sigma$ for $\sigma\in\Sigma\setminus\{\sigma_0\}$ are unramified over $k$
and independent modulo constants. The same holds after restriction to
$k(\T)$ since this field is purely transcendental over $k(W)$, by
Claim~\ref{lem:torsor-norms}. As $n-5\geq1$, no smooth projective
compactification $\mathcal T^c$ of $\T$ is universally $\CH_0$-trivial by
\cite[Theorem~2.11 and Proposition~2.15]{Mer08}. Thus, $\T$ is
not retract $k$-rational, and not stably $k$-rational.
\end{proof}

\begin{rmk}\label{rmk:explicit-Q}
For $k=\Q$ and $n=6$, we may take $p=17$, $a=3$ and $c=4$. Taking $\beta=1,2$ gives
$\Sigma=\{-11,1\}$. Thus~\eqref{eq:many} becomes
\[
 x_1^2+24x_1x_3-3z^2x_3^2=(z^2-3)(z+11)(z-1)x_2^2.
\]
Let $X$ be the corresponding conic bundle over $\Q$ and let $O$ be
the point $[x_1':x_2:x_3']=[1:1:0]$ over $w=0$, where
$x_1'=w^2x_1$ and $x_3'=wx_3$ on the overlap.
The universal torsor over $X$ trivial over $O$
is not retract $\Q$-rational.
\end{rmk}

\section{Specialization of rational curves}\label{sec:obstructions}

Let $K$ be a field of characteristic zero, let $\bK$ be an algebraic
closure of $K$ and let $\nu$ be a valuation on $\bK$. We denote by
$\Gamma$ the value group of $K$, by $\kappa$ and $\bkappa$ the residue
fields of $K$ and $\bK$, respectively, and by $\red\colon\P^1(\bK)\to\P^1(\bkappa)$ the reduction map. For an integral element $b\in\bK$, we denote its reduction by $\bar b$.
For $f\in K(T)$ and $r\in\bK^\times$, let $f_r\in\P^1(\bkappa(T))$ be
the reduction of $f(rT)\in \P^1(\bK(T))$ with respect to the Gauss valuation.

\begin{prop}\label{prop:mainlocal}
Assume that $\on{char}(\kappa)\ne2$. Let $\alpha\in\Br(K(z))[2]$, let $a_1,a_2\in K^\times$ and let $b_{ij}\in K$, $1\leq i\leq 2$, $1\leq j\leq 4$, be integral elements. Assume that
\begin{enumerate}[label=\textup{(\roman*)}]
 \item for every $i$, the elements $\bar b_{i1},\dots,\bar b_{i4}$ are pairwise distinct,
 \item $\partial_{b_{ij}}\alpha=[a_i]\in K^\times/K^{\times 2}$ for every $i,j$, and
 \item the images of $\nu(a_1)$ and $\nu(a_2)$ in $\Gamma/2\Gamma$ are linearly independent.
\end{enumerate}
Let $f\colon\P^1_K\to\P^1_K$ be a nonconstant morphism
such that $f^*\alpha$ is unramified at every point lying
over one of the $b_{ij}$. Then $f_r$ is constant for every
$r\in\bK^\times$. In particular, the composite
\[
 \red\circ f\colon\P^1(K)\longrightarrow\P^1(\kappa)
\]
is constant.
\end{prop}

\begin{proof}
Suppose that $f_r$ is nonconstant for some $r\in\bK^\times$.
The restriction of the Gauss valuation on $\bK(T)$ to $K(rT)$ has
value group $\Gamma_r\coloneqq\Gamma+\Z\nu(r)$. Multiplication by
two induces an isomorphism
\[
 (\Gamma_r/\Gamma)[2]\xrightarrow{\sim}
 \ker\bigl(\Gamma/2\Gamma\to\Gamma_r/2\Gamma_r\bigr).
\]
Since $\Gamma_r/\Gamma$ is cyclic, this kernel has order at most
two. By (iii), we may choose $i$ such that $\nu(a_i)\notin2\Gamma_r$.
Put 
$$
P(z)\coloneqq\prod_{j=1}^4(z-b_{ij}).
$$
At a point $y$ over
$b_{ij}$ with ramification index $e_y$, we have
\[
 \partial_y(a_i,P(f))=e_y[a_i]=\partial_y(f^*\alpha)=0,
\]
by (i) and (ii). The other residues vanish since the poles of $P(f)$
have order divisible by four. Thus, 
$$
(a_i,P(f))\in\Br(\P^1_K)=\Br(K).
$$
Evaluating at a $K$-point where $P(f)$ is a unit, we obtain
$(a_i,P(f))=(a_i,c)$ for some $c\in K^\times$. Hence
$P(f)=c(A^2-a_iB^2)$ for some $A,B\in K(T)$.
Since $f_r$ is nonconstant,
\[
 P(f(rT))=cA(rT)^2-ca_iB(rT)^2
\]
has valuation zero and reduces to $\overline P(f_r)$. Since
$\nu(a_i)\notin2\Gamma_r$, the two terms on the right have distinct
valuations, and hence exactly one has valuation zero. Both terms are
squares in $\bK(T)$, so $\overline P(f_r)$ is a square in $\bkappa(T)$. This gives a nonconstant rational map from
$\P^1_{\bkappa}$ to the smooth projective model of $y^2=\overline P(z)$
which has genus one by (i), a contradiction.

Suppose that $\red\circ f$ is nonconstant on $\P^1(K)$. After a change
of coordinates on the source we may assume that
$\red(f(0))\neq\red(f(\infty))$. Let $d=\deg f$ and write
\[
f(T)
=\left[\sum_{j=0}^d c_{1,j}T^j:\sum_{j=0}^d c_{2,j}T^j\right],
\]
where the two polynomials are coprime. Set
\[
C_j=(c_{1,j},c_{2,j}),\qquad h_j=\min\{\nu(c_{1,j}),\nu(c_{2,j})\}.
\]
As $\lambda$ decreases in $\nu(\bK^\times)$, the index
minimizing $h_j+j\lambda$ goes from $0$ to $d$. Each change from $i$
to $j$ occurs at 
$$
\lambda=(h_i-h_j)/(j-i)\in\nu(\bK^\times),
$$
where
both indices attain the minimum. Since $\red([C_0])\neq\red([C_d])$, for
some $\lambda$ two minimizing indices give distinct reductions
$\red([C_j])$. Choose $r$ with $\nu(r)=\lambda$. Dividing the pair
defining $f(rT)$ by a coefficient of least valuation, we obtain two
nonproportional polynomials after reduction. Thus $f_r$ is nonconstant,
contrary to the first assertion applied in new coordinates.
\end{proof}

\section{Conic bundle with eight singular fibers}
\label{sec:conics}

We will use the following variant of \cite[Proposition~2.8.12]{CTS87}.

\begin{lemma}\label{lem:torsor}
Let $X$ be a smooth projective geometrically integral variety over a field $k$ of characteristic zero, and let $\T\to X$ be a torsor under a $k$-torus $S$. Suppose that there exist $x_1,x_2\in X(k)$ which are rationally equivalent but not $R$-equivalent, and that the fiber of $\T$ over $x_1$ is trivial. Then $\T$ is not retract $k$-rational.
\end{lemma}

\begin{proof}
Since $[x_1]=[x_2]$ in $\CH_0(X)$, the evaluation pairing
\[
 \CH_0(X)\times \rH^1(X,S)\to \rH^1(k,S)
\]
of \cite[Proposition~12(ii)]{CTS77} shows that $x_1$ and $x_2$ both lift to $k$-points of $\T$. Let $\mathcal T^c$ be a smooth projective compactification of $\T$ such that $\T\to X$ extends to a morphism $\mathcal T^c\to X$. If $\T$ were retract $k$-rational, then $\mathcal T^c(k)/R$ would be trivial \cite[Théorème~3.7]{CT18}, and hence $x_1$ and $x_2$ would be $R$-equivalent on $X$, a contradiction.
\end{proof}

For the rest of this section, $k$ is one of the following fields:
\begin{enumerate}[label=\textup{(\roman*)}]
    \item $k=\Q(s,t)$, where $s,t$ are algebraically independent variables
    \item $k=\Q(t)$ or $\Q_p(t)$, where $t$ is an algebraically independent variable with $s=p$ an odd prime.
\end{enumerate}
In case (ii), we write $X$ for $X_p$ in Theorem~\ref{thm:mixed} and $O$ for the
image of $O_p$ in $X(k)$.
 We recall the construction of $X$ in Theorems~\ref{thm:surface} and~\ref{thm:mixed}. Set
\begin{equation*}
     Q(z)\coloneqq z^2+z-1,\, G_1(z)\coloneqq Q(z)^2-z^2(1+tz/s),\, G_2(z)\coloneqq G_1(z)+tz^3.
\end{equation*}
Consider the conic bundle $\pi\colon X\to\P^1_k$, with eight singular geometric fibers, 
given by
\begin{equation*}
 y_0^2=G_1(z)y_1^2+sG_2(z)y_2^2,
\end{equation*}
where on the other affine chart of $\P^1_k$ we let $w\coloneqq 1/z$ and $y_0'\coloneqq w^2y_0$.
The curve 
\begin{equation*}
E:=\{ y_2=0\}\subset X
\end{equation*}
is an elliptic curve with origin $O$, given by $[y_0':y_1:y_2]=[1:1:0]$ over $w=0$.
Writing $y\coloneqq y_0/y_1$, we let $A\coloneqq(0,-1)$ on $y^2=G_1(z)$ and $D\coloneqq 2A$.

The common specialization of $G_1$ and $G_2$ at $t=0$ is
\begin{equation}\label{eq:special}
 G_0(z)\coloneqq Q(z)^2-z^2=(z^2-1)(z^2+2z-1),\qquad \disc(G_0)=512=2^9.
\end{equation}
Thus $G_1=G_0-(t/s)z^3$ and $G_2=G_0+(t-t/s)z^3$.

\begin{lemma}\label{lem:red}
Suppose that $k$ is endowed with a valuation $\nu$ with value group $\Gamma$ and residue field $\kappa$ of characteristic different from $2$. Assume that $\nu(t)>0$, $\nu(t/s)>0$ and that the images of $\nu(s)$ and $\nu(t)$ in $\Gamma/2\Gamma$ are linearly independent. Then the composite
\begin{equation}\label{eq:red}
 \rho_k\colon X(k)\xlongrightarrow{\pi}\P^1(k)\xlongrightarrow{\red}\P^1(\kappa)
\end{equation}
factors through $X(k)/R$.
\end{lemma}

\begin{proof}
By \cite[Tag~0ASK]{Stacks}, passing to the fraction field of the strict henselization of the valuation ring of $k$ preserves the value group, so we may assume that $k$ is henselian with separably closed residue field. Let $\gamma\colon\P^1_k\to X$ be a morphism such that $f\coloneqq\pi\circ\gamma$ is nonconstant. Since $\gamma$ gives a rational point of the pullback of the generic conic by $f$, we have $f^*\alpha=0$, where
\[
 \alpha\coloneqq(sG_2(z),G_1(z))\in\Br(k(z))[2].
\]

Since $\nu(t),\nu(t/s)>0$, both $G_1$ and $G_2$ reduce to $\overline G_0$. By \eqref{eq:special} and Hensel's lemma, each of them has four roots in $k$ with pairwise distinct nonzero reductions. Since every unit of the valuation ring is a square, we have
\begin{equation}\label{eq:residues}
 \partial_b\alpha=
 \begin{cases}
 [G_1(b)]=[-tb^3]=[t]\in k^\times/k^{\times 2} & \text{if }G_2(b)=0,\\
 [sG_2(b)]=[stb^3]=[st]\in k^\times/k^{\times 2} & \text{if }G_1(b)=0.
 \end{cases}
\end{equation}
Since the images of $\nu(t)$ and $\nu(st)$ in $\Gamma/2\Gamma$ are linearly independent, it follows from \eqref{eq:residues} and Proposition~\ref{prop:mainlocal} that $\rho_k\circ\gamma$ is constant on $\P^1(k)$.
\end{proof}

 Since both $G_1$ and $G_2$ specialize to $G_0$ at $t=0$, they have simple roots by \eqref{eq:special}, and since $G_2-G_1=tz^3$ and $G_2(0)=1$ they are relatively prime.

\begin{claim}\label{clm:conics-surface}
The surface $X$ is smooth, projective and
$k$-unirational, and $\pi$ has eight singular geometric fibers.
\end{claim}

\begin{proof}
The determinant $sG_1G_2$ of the form in~\eqref{eq:surface}
has eight simple zeros and the fiber at infinity is the smooth conic
$(y_0')^2=y_1^2+sy_2^2$. Thus $X$ is a smooth hypersurface
in a $\P^2$-bundle over $\P^1_k$ and $\pi$ has eight singular
geometric fibers.

We prove that $X$ is $k$-unirational. Let $z$ be an affine
coordinate on the source $\P^1_k$, and consider the morphism
of degree four
\[
 \phi\colon\P^1_k\longrightarrow\P^1_k,\qquad
 z\longmapsto u=-\frac{(z^2+s)^2}{4tz^2}.
\]
Set $h\coloneqq(z^2+s)/(2z)$, so that $u=-h^2/t$, and let
\[
 r\coloneqq(z^2-s)/(2z),\qquad
 d\coloneqq uh,\qquad b\coloneqq ur/s.
\]
Write $q\coloneqq Q(u)$ and abbreviate $G_i(u)$ to $G_i$
for $i=1,2$.
Since $h^2-r^2=s$, we have $G_1=q^2+sb^2$ and
$G_2=G_1-d^2$ in $k(z)$. It follows that
\[
 (G_1+qd)^2-G_1(q+d)^2
 =(G_1-q^2)(G_1-d^2)=sG_2b^2.
\]
Thus $[G_1+qd:q+d:b]$ is a $k(z)$-point of the pullback
of the generic conic. The base change of $\pi$ by the above
morphism is therefore birational to $\P^1_k\times\P^1_k$,
and hence $X$ is $k$-unirational, as desired.
\end{proof}
 Since $G_1$ is
separable of degree four, $E$ is smooth of genus one. Letting $A'$ and $O'$ be the other points of $E$ over $0$ and $\infty$, respectively, we have
\begin{equation}\label{eq:div}
 \divi_E(z)=A+A'-O-O'.
\end{equation}

\begin{claim}\label{clm:conics-multiples}
For every $m\in\Z$, we have
\begin{equation}\label{eq:multiples}
 [mD]=[O]\quad\text{in }\CH_0(X).
\end{equation}
\end{claim}

\begin{proof}
Since the fibers of $\pi$ over $0$ and $\infty$ are split conics, pushing forward \eqref{eq:div} to $X$ we obtain $2[A]=2[O]$ in $\CH_0(X)$. Let $i\colon E\hookrightarrow X$ be the inclusion, so that the composite homomorphism
\[
 E(k)\xlongrightarrow{\sim}\Pic^0(E)\xlongrightarrow{i_*}\CH_0(X)
\]
sends $B\in E(k)$ to $[B]-[O]$ and hence $D=2A$ to zero. This proves~\eqref{eq:multiples}.
\end{proof}

By~\eqref{eq:special}, $E$ has good reduction at $t=0$, with special fiber obtained by base change from the curve $E_0$ over $\Q$ given by $y^2=G_0(z)$. We denote the specializations of $A,D,O$ by $A_0,D_0,O_0$ at $t=0$, respectively.

\begin{claim}\label{clm:conics-specialization}
We have $D_0=(5/4,21/16)$, and $D_0$ has infinite order in $E_0(\Q)$.
\end{claim}

\begin{proof}
On $E_0$ the function
\[
\theta\coloneqq\frac{y+Q(z)}{z^2}
=\frac{1}{Q(z)-y}
\]
has polar divisor $2A_0$ and takes the value $2$
at $O_0$ and $B_0\coloneqq(5/4,21/16)$. Thus
$$
\divi_{E_0}(\theta-2)=O_0+B_0-2A_0,
$$
and hence $D_0=2A_0=B_0$ in $E_0(\Q)$.
A calculation gives $\#E_0(\F_3)=6$ and $\#E_0(\F_5)=8$. Since at every prime $p$ of good reduction the reduction map is injective on the prime-to-$p$ torsion subgroup of $E_0(\Q)$ (see e.g. \cite[Proposition~VII.3.1(b)]{Sil09}), we deduce that the order of the torsion subgroup of $E_0(\Q)$ divides $2$. As $2A_0=D_0\neq O_0$, we conclude that the point $D_0$ has infinite order.
\end{proof}

\begin{proof}[Proof of Theorems~\ref{thm:surface} and~\ref{thm:mixed}]
The first assertion of each theorem follows from Claim~\ref{clm:conics-surface}.
We consider the following cases:
\begin{enumerate}[label=\textup{(\roman*)}]
 \item $k=\Q(s,t)$.
 \item $s=p$ and $k=\Q(t)$ or $\Q_p(t)$.
\end{enumerate}
We compose the $t$-adic valuation on $k$ with the $s$-adic valuation in case (i) and the $p$-adic valuation in case (ii). The resulting valuation $\nu$ has value group $\Z^2$ endowed with the lexicographic order and satisfies $\nu(t)=(1,0)$ and $\nu(s)=(0,1)$. In particular, the hypotheses of Lemma~\ref{lem:red} are satisfied. Since specialization commutes with the group law and $E_0,D_0$ are defined over $\Q$, for every $m\in\Z$ we have
\[
 \rho_k(mD)=
 \begin{cases}
 z(mD_0)\in\P^1(\Q)&\text{in case (i)},\\
 \overline{z(mD_0)}\in\P^1(\F_p)&\text{in case (ii)},
 \end{cases}
\]
where the bar denotes reduction modulo $p$.

Since $D_0$ has infinite order by Claim~\ref{clm:conics-specialization} and $z\colon E_0\to\P^1_\Q$ has degree two, the set $S\coloneqq\{z(mD_0):m\in\Z\}\subset\P^1(\Q)$ is infinite. Moreover, the reductions of $z(O_0)=\infty$ and $z(D_0)=5/4$ are distinct for every odd prime $p$, and the reduction map $\P^1(\Q)\to\P^1(\F_p)$ is injective on any given finite subset of $S$ for all sufficiently large primes $p$. The assertions about the fibers of~\eqref{eq:ch} now follow from Claim~\ref{clm:conics-multiples} and Lemma~\ref{lem:red}.

In both cases $O$ and $D$ are rationally equivalent but not $R$-equivalent over $k$. The torsors are not retract $k$-rational by Lemma~\ref{lem:torsor}.
\end{proof}

\section{Del Pezzo surfaces of degree two}\label{sec:dp2}

Let $k=\Q(s,t)$, or $\Q(s)$, or $\Q_7(s)$, where in the latter two cases we set $t=7$. Consider 
$$
X\subset\P^1_k\times\P^2_k,
$$ 
given on the standard affine chart of $\mathbb P^1_k$
with coordinate $z$ by
\begin{equation}\label{eq:sixfibers}
 (tz^2-1)y_0^2-(tz^2-4)y_1^2+s(t(z-1)^2-9)y_2^2=0.
\end{equation}
Set $r\coloneqq\sqrt t$. A direct computation shows:
\begin{claim}
\label{clm:dp2surface}
The surface $X$ is a smooth del Pezzo surface
of degree two. Projection onto the first factor $\pi\colon X\to\P^1_k$ is a conic bundle with six singular
geometric fibers, each a union of two distinct lines, over
\[
 z_{\pm1}\coloneqq\pm1/r,\qquad z_{\pm2}\coloneqq\pm2/r,\qquad
 z_{\pm3}\coloneqq1\pm3/r.
\]
\end{claim}


Since $X$ has a rational point, 
$$
O\coloneqq(0,[2:1:0])\in X(k),
$$
it is $k$-unirational, 
by \cite[Corollary~8]{KM17}. 
Let 
$$
\T\longrightarrow X
$$ 
be the universal torsor trivial over $O$ and $\mathcal T^c$ a smooth projective compactification of $\T$. 

The splitting field of the fiber over $z_i$ is
$k(r,\sqrt{a_i})$, where
\begin{equation}\label{eq:splitclasses}
 a_i\coloneqq
 \begin{cases}
 s(9-(i-r)^2)/3 & \text{if }i=\pm1,\pm2,\\
 ((i+r)^2-4)/((i+r)^2-1) & \text{if }i=\pm3.
 \end{cases}
\end{equation}
We view $k$ as a subfield of $k_1\coloneqq\Q_7(s)$. In particular, if $k=\Q(s,t)$, we map $t$ to a
transcendental element of $\Q_7$ of valuation one.
In all three cases, $\Q_7(r)/\Q_7$ is a totally ramified quadratic extension with uniformizer $r$ and residue field $\F_7$ (see \cite[Chapter~I, Section~6]{Ser79}). Set 
$$
d_1\coloneqq3s, \quad d_2\coloneqq s, \quad d_3\coloneqq3.
$$

\begin{claim}\label{clm:dp2splitting}
For $i=1,2,3$, the fibers over $z_i$ and $z_{-i}$ have the same quadratic
splitting field $k_1(r,\sqrt{d_i})$ over $k_1(r)$. The surface $X$ has Picard rank two.
\end{claim}

\begin{proof}
By~\eqref{eq:splitclasses}, the elements $a_{\pm i}/d_i\in\Q_7(r)$
reduce modulo $r$ to $8/9$, $5/3$ and $5/24$, respectively, all equal
to $4$ in $\F_7$. Thus they are squares by Hensel's lemma. Since $3$
is a nonsquare in $\F_7$, none of $3s,s,3$ is a square in $\Q_7(r)(s)$.
In particular, each singular fiber is nonsplit over $k(r)$.
\end{proof}

The discriminant divisor of $\pi$ consists of three closed points, each with residue field $k(r)$, represented by $z_1,z_2,z_3$.
For $i=1,2,3$, let $N_i$ be the norm from $k(r,\sqrt{a_i})$ to $k(r)$.
Let $U$ be the complement in $\P^1_k$ of the locus of singular fibers and infinity
and  $X_U\coloneqq\pi^{-1}(U)$.  Let $W^\circ$ be the $U$-scheme defined by
\begin{equation}\label{eq:dp2norms}
N_i(w_i)=u-v/z_i\quad(i=1,2,3),\qquad v=zu,\qquad u\neq0,
\end{equation}
where $w_i$ is the coordinate on $\mathrm{Res}_{k(r,\sqrt{a_i})/k}(\A^1_{k(r,\sqrt{a_i})})$.

\begin{claim}\label{clm:dp2points}
There exist $O',O''\in\T(k)$ over $O$ with
\begin{equation}
\label{eqn:o2}
 (u,w_1,w_2,w_3)(O')=(1,1,1,1),\qquad
 (u,w_1,w_2,w_3)(O'')=(t,r,r,r).
\end{equation}
\end{claim}
\begin{proof}
Applying Lemma~\ref{lem:conic-bundles} with 
$z$ and $w$ interchanged, so that the singular values
are represented by $b=1/z_i$, we see that the
restriction of $\T$ to $X_U$ is a $\G_m$-torsor over
$X_U\times_U W^\circ$.
Since $\pi(O)=0$, we have $v=0$ over $O$.
The tuples
\[
(u,w_1,w_2,w_3)=(1,1,1,1),\qquad (t,r,r,r)
\]
both satisfy~\eqref{eq:dp2norms}, since
$N_i(1)=1$ and $N_i(r)=r^2=t$ for $i=1,2,3$.
With $O$, they yield $k$-points of
$X_U\times_U W^\circ$, lifting to $k$-points
of $\T$, by Hilbert~90.
\end{proof}

Fix $O',O''$ as in \eqref{eqn:o2}. 
We distinguish
them in $\CH_0(\mathcal T^c_{k_1})$ by an unramified class $(3,s,f)$, for some $f\in k_1(\T)^\times$ with $f(O')=1$ and $f(O'')=-t$.

\begin{claim}\label{clm:dp2-field}
The classes of $t,3,s$ are independent modulo squares in $k_1$, and
$(3,s,-t)\neq0$ in $\rH^3(k_1,\Q/\Z(2))$.
\end{claim}

\begin{proof}
Since $v_7(t)=1$ and $3$ is a nonsquare modulo $7$, the classes of $t,3$
are independent modulo squares in $\Q_7$.
Taking
successive residues of $(3,s,-t)$ at $s$ and $7$ gives the nonsquare class of $3$ in $\F_7$.
\end{proof}
For $i=1,2$, we have $z_i=i/r$ and $k_1(r,\sqrt{a_i})=k_1(r,\sqrt{d_i})$
is biquadratic over $k_1$ by Claims~\ref{clm:dp2splitting}
and~\ref{clm:dp2-field}. Thus, we may write $w_i=\chi_i+r\psi_i$ with
$\chi_i,\psi_i\in k_1(\T)(\sqrt{d_i})$, and set \[A_i\coloneqq N_{k_1(\T)(\sqrt{d_i})/k_1(\T)}(\chi_i),\qquad B_i\coloneqq N_{k_1(\T)(\sqrt{d_i})/k_1(\T)}(\psi_i).\] Comparing coefficients
of $1$ in~\eqref{eq:dp2norms} gives $A_i+tB_i=u$, and hence
\begin{equation}\label{eq:dp2-f}
 f\coloneqq A_1-tB_2=A_2-tB_1\in k_1(\T)^\times.
\end{equation}
Since $w_i(O')=1$ and $w_i(O'')=r$ by Claim~\ref{clm:dp2points}, 
$f(O')=1$ and $f(O'')=-t$.

\begin{claim}\label{clm:dp2-unramified}
The class $$
\eta\coloneqq(3,s,f)\in \rH^3(k_1(\T),\Q/\Z(2))
$$ 
is unramified
over $k_1$. Moreover, $\eta\notin\rH^3(k_1,\Q/\Z(2))$.
\end{claim}

\begin{proof}
Let $\nu$ be a discrete valuation of $k_1(\T)$ trivial on $k_1$, with
residue field $\kappa$. Since $\partial_\nu(\eta)=\nu(f)(3,s)$, we
may assume that $(3,s)\neq0$ in $\Br(\kappa)$. It suffices to show that $\nu(f)$ is even. 

Since $\sqrt2\in\Q_7$, we know that  $-1=N_{k_1(\sqrt3)/k_1}(\sqrt2+\sqrt3)$ is a norm from \(k_1(\sqrt3)\). It follows that $(3,-1)=(3,3)=0$, so neither $s$ nor $3s$ is a
square in $\kappa$. Thus $\nu(A_i),\nu(B_i)$ are even for $i=1,2$. 
Comparing coefficients of $r$ in~\eqref{eq:dp2norms}, we obtain
\[
\chi_i\overline{\psi_i}+\overline{\chi_i}\psi_i=-v/i\quad\text{in $k_1(\T)$,}
\]
where the bar denotes conjugation in $k_1(\T)(\sqrt{d_i})/k_1(\T)$. Thus
\[
\chi_i\overline{\psi_i}=-v/(2i)+\sqrt{d_i}\ell_i\quad\text{in $k_1(\T)(\sqrt{d_i})$}
\]
for some $\ell_i\in k_1(\T)$. Taking norms gives
$$
A_iB_i=v^2/(4i^2)-d_i\ell_i^2,
$$
so by~\eqref{eq:dp2-f},
\[
f(B_1-B_2)=A_1B_1-A_2B_2=3(v/4)^2+s\ell_2^2-3s\ell_1^2\quad\text{in $k_1(\T)$.}
\]
Choose $i\in\{1,2\}$ such that 
$$
\nu(B_i)=\min\{\nu(B_1),\nu(B_2)\}.
$$
The norm form
$\langle1,-3,-s,3s\rangle$ of the quaternion algebra $(3,s)$ is anisotropic over $\kappa$ (see \cite[Proposition~1.1.7]{GS06}), and
so is $\langle3,s,-3s\rangle$. Thus (cf. \cite[proof of Proposition~VI.1.9]{Lam05})
\[
 \begin{aligned}
 \nu(f)+\nu(B_i)\leq\nu\bigl(f(B_1-B_2)\bigr)
 =2\min\{\nu(v),\nu(\ell_1),\nu(\ell_2)\}
 \leq\nu(A_iB_i).
 \end{aligned}
\]
Hence $\nu(f)\leq\nu(A_i)$. If the inequality is strict,
$f=A_i-tB_{3-i}$ gives $\nu(f)=\nu(B_{3-i})$. In either case,
$\nu(f)$ is even.
Since 
\[
\eta(O')=(3,s,1)=0,\quad\text{and}\quad  \eta(O'')=(3,s,-t)\neq 0
\]
by Claim~\ref{clm:dp2-field}, we know that $\eta$ is not a constant class.
\end{proof}
\begin{claim}\label{clm:dp2-cycles}
The difference $[O'']-[O']$ has order two in $\CH_0(\mathcal T^c)$ for every smooth
projective compactification $\mathcal T^c$ of $\T$. 
\end{claim}

\begin{proof}
By Claim~\ref{clm:dp2-unramified} and \cite[Section~2.4]{Mer08}, evaluation of $\eta$ induces a homomorphism
\[
\CH_0(\mathcal T^c_{k_1})\longrightarrow \rH^3(k_1,\Q/\Z(2)).
\]
This map sends $[O'']-[O']$ (after base change to $k_1$) to $(3,s,-t)$, which is nonzero by Claim~\ref{clm:dp2-field}.

Set $F\coloneqq k(r)$ and consider the double cover of the fiber of $\T_F$ over $O$ given by $c^2=u$. Since $z_{\pm1},z_{\pm2},z_{\pm3}\in F$, the discriminant divisor of $\pi_F$ consists of six $F$-rational points. For $i=1,2,3$, let $w_i'$ and $w_{-i}'$ denote the two
components of $w_i/c$ after base change to $F$, corresponding
to the embeddings $r\mapsto r$ and $r\mapsto-r$, respectively.
Then the norm equations become
\[
N_{F(\sqrt{a_i})/F}(w_i')=1,
\qquad i=\pm1,\pm2,\pm3.
\]Thus the cover is a $\G_m$-torsor over
\[
\G_{m,F}\times_F\prod_{i=\pm1,\pm2,\pm3} C_i,\] where
\[C_i\coloneqq\{N_{F(\sqrt{a_i})/F}(w_i')=1\}\subset\mathrm{Res}_{F(\sqrt{a_i})/F}(\A^1_{F(\sqrt{a_i})})\simeq\A^2_F.
\]
Each $C_i$ is a smooth affine conic with an $F$-point given by $w_i'=1$, hence is $F$-rational. Since every $\G_m$-torsor is Zariski locally trivial, the cover is smooth and $F$-rational. The points $O',O''$ lift to $F$-points with $c=1,r$, respectively, so their images in $\mathcal T^c(F)$ are $R$-equivalent by \cite[Remarque~2.8.6]{CTS87}. Thus, $[O'']=[O']$ in $\CH_0(\mathcal T^c_F)$, and restriction-corestriction gives $2([O'']-[O'])=0$ in $\CH_0(\mathcal T^c_k)$.
\end{proof}

\begin{proof}[Proof of Theorem~\ref{thm:dp2}]
Claims~\ref{clm:dp2surface} and~\ref{clm:dp2splitting}
give the assertions about $X$. If $\T$ were retract $k$-rational, the degree map
$\CH_0(\mathcal T^c)\to\Z$ would be an isomorphism, by
\cite[Theorem~2.11 and Proposition~2.15]{Mer08}, contradicting
Claim~\ref{clm:dp2-cycles}.
\end{proof}

\begin{rmk}
If $k=\Q(s,t)$, one can show that $\rH^1(k,\Sym^2\Pic(\overline X))=0$, and
hence, by \cite[Th\'eor\`eme~4.7(3)]{Cao18}, that
\[
 \rH^3_{\mathrm{nr}}(k(\T)/k,\Q/\Z(2))=\rH^3(k,\Q/\Z(2)).
\]
However, Claims~\ref{clm:dp2-field}
and~\ref{clm:dp2-unramified} show that $\mathcal T^c$ is not universally $\CH_0$-trivial, already implying that $\T$ is not retract $k$-rational. Claim~\ref{clm:dp2-cycles} proves the stronger statement that $\mathcal T^c$ is not $\CH_0$-trivial over $k$.
\end{rmk}

\subsection*{Examples with Picard rank one}
Let $k=\mathbb Q(s)$, and $X$ the surface given by~\eqref{eq:sixfibers} with $t=7$.
Let $\gamma$ be the Geiser involution of $X$. Recall that $\pi^{-1}(0)$ is a smooth conic containing $O$.
Choose a $k$-point $x\in\pi^{-1}(0)$
not lying on
 an exceptional curve or on the ramification divisor of the
anticanonical morphism $X\to \mathbb P^2$.
Let
$
\varphi\colon \tilde X\longrightarrow X
$
be the blowup of $X$ at $\gamma(x)$. Then $\tilde X$ is a smooth del Pezzo surface of degree one.

\begin{cor}\label{coro:dP1rk1}
Let $\tilde X'$ be the twist of $\tilde X$ by the Bertini involution with respect
to the extension $k':=k(\sqrt{2})$ of $k$.
Then 
\[
\mathrm {rk}\operatorname{Pic}(\tilde X')=1.
\]
Let $\mathcal T'\to \tilde X'$ be the universal torsor trivial over the base point
$O_1$ of $|-K_{\tilde X'}|$. 
Then \[
 \rH^3_{\mathrm{nr}}(k_1(\mathcal T')/k_1,\Q/\Z(2))
 \big/\rH^3(k_1,\Q/\Z(2))\neq0.
\]
In particular, $\mathcal T'$ is not
retract $k$-rational.
\end{cor}

\begin{proof}
The anticanonical pencil on $\tilde X$ consists of the strict transforms
of the inverse images of lines through the common image of $x$
and $\gamma(x)$ in $\mathbb P^2$. Its unique base point is therefore
$x$, which is fixed by the Bertini involution and descends to $O_1$ on $\tilde X'$.
Since $\sqrt{2}\in\mathbb Q_7$, we have
\[
k\subset k'\subset k_1:=\mathbb Q_7(s).
\]
By Claim~\ref{clm:dp2splitting}, 
\[
\operatorname{rk}\operatorname{Pic}(\tilde X_{k'})=\operatorname{rk}\operatorname{Pic}(\tilde X)
=3.
\]
The action of $\operatorname{Gal}(k'/k)$ on $\operatorname{Pic}(\tilde X_{k'})$ is trivial.
The Bertini involution $\iota$ fixes $K_{\widetilde X}$
and acts by $-1$ on its orthogonal complement in
$\Pic(\tilde X_{\overline k})$.
We obtain
\[
\operatorname{Pic}(\tilde X')
\simeq\operatorname{Pic}(\tilde X_{k'})^\iota
\simeq\mathbb Z.
\]
Since $\pi(x)=0$, the tuple
\[
(u,v,w_1,w_2,w_3)=(1,0,1,1,1)
\]
satisfies~\eqref{eq:dp2norms} over $x$. By Lemma~2.1 and Hilbert's Theorem~90,
$x$ lifts to a $k$-point of $\T$.
Since
\[
\Pic(\widetilde X_{\overline k})
=\varphi^*\Pic(X_{\overline k})\oplus\Z,
\]
the universal torsor over $\widetilde X$ trivial over $x$
is a $\G_m$-torsor over $\varphi^*\T$, and hence is
$k$-birational to $\T\times\G_m$ by Hilbert's Theorem~90.
Since the pointed surfaces $(\tilde X',O_1)$ and $(\tilde X,x)$ are isomorphic
over $k_1$, it follows that $\T'_{k_1}$ is $k_1$-birational to
$\T_{k_1}\times\mathbb G_m$.
By Claims~\ref{clm:dp2-field} and~\ref{clm:dp2-unramified}
and stable birational invariance of unramified cohomology,
we have
\[
 \rH^3_{\mathrm{nr}}(k_1(\mathcal T')/k_1,\Q/\Z(2))
 \big/\rH^3(k_1,\Q/\Z(2))\neq0.\qedhere
\]
\end{proof}

Let  $X'$
be the twist of $X$ by the Geiser involution with respect to $k(\sqrt{2})/k$.
Note that $O$ is fixed by the Geiser involution and descends to a $k$-rational point $O_2$ on $X'$. Similarly, we have:
\begin{cor}\label{coro:dP2rk1}
 The surface $X'$ over $k$ is a del Pezzo surface of degree two with Picard rank one. The universal torsor over $X'$ trivial over $O_2$ is not retract $k$-rational.
\end{cor}

\begin{proof}[Proof of Corollary~\ref{coro:1-2}]
    This follows from Corollaries~\ref{coro:dP1rk1} and~\ref{coro:dP2rk1}
\end{proof}


\begin{thebibliography}{BCTSSD85}
\raggedright

\bibitem[BCTSSD85]{BCTSSD85}
A. Beauville, J.-L. Colliot-Thélène, J.-J. Sansuc and P. Swinnerton-Dyer, \emph{Variétés stablement rationnelles non rationnelles}, Ann. of Math. (2) \textbf{121} (1985), no.~2, 283--318.

\bibitem[Cao18]{Cao18cell}
Y. Cao,
\emph{Cohomologie non ramifi\'ee de degr\'e 3~: vari\'et\'es
cellulaires et surfaces de del Pezzo de degr\'e au moins 5},
Ann. K-Theory \textbf{3} (2018), no.~1, 157--171.

\bibitem[Cao18b]{Cao18}
Y. Cao, \emph{Troisième groupe de cohomologie non ramifiée des torseurs universels sur les surfaces rationnelles}, \href{https://doi.org/10.46298/epiga.2018.volume2.3302}{Épijournal Géom. Algébrique \textbf{2} (2018), Art.~12, 27 pp.}

\bibitem[CLS11]{CLS11}
D.~A. Cox, J.~B. Little and H.~K. Schenck,
\emph{Toric varieties}, Graduate Studies in Mathematics, vol.~124,
American Mathematical Society, Providence, RI, 2011.

\bibitem[CT92]{CT92}
J.-L. Colliot-Th\'el\`ene,
\emph{L'arithm\'etique des vari\'et\'es rationnelles},
Ann. Fac. Sci. Toulouse Math. (6) \textbf{1} (1992), no.~3, 295--336.

\bibitem[CT18]{CT18}
J.-L. Colliot-Thélène, \emph{Non rationalité stable sur les corps quelconques}, \href{https://arxiv.org/abs/1806.00606}{arXiv:1806.00606}, 2018.

\bibitem[CT23]{CT23}
J.-L. Colliot-Thélène, \emph{Une liste de problèmes}, in Mathematics Going Forward. Collected Mathematical Brushstrokes, Lecture Notes in Math. \textbf{2313}, Springer, Cham, 2023, 7--27, \href{https://arxiv.org/abs/2212.05791}{arXiv:2212.05791}.

\bibitem[CTS77]{CTS77}
J.-L. Colliot-Thélène and J.-J. Sansuc, \emph{La $R$-équivalence sur les tores}, Ann. Sci. École Norm. Sup. (4) \textbf{10} (1977), no.~2, 175--229.

\bibitem[CTS80]{CTS80}
J.-L. Colliot-Thélène and J.-J. Sansuc, \emph{La descente sur les variétés rationnelles}, in Journées de géométrie algébrique d'Angers (1979), Sijthoff \& Noordhoff, Alphen aan den Rijn, 1980, 223--237.

\bibitem[CTS87]{CTS87}
J.-L. Colliot-Thélène and J.-J. Sansuc, \emph{La descente sur les variétés rationnelles, II}, \href{https://doi.org/10.1215/S0012-7094-87-05420-2}{Duke Math. J. \textbf{54} (1987), no.~2, 375--492}.

\bibitem[CTSk87]{CTSk87}
J.-L. Colliot-Thélène and A.~N. Skorobogatov, \emph{$R$-equivalence on conic bundles of degree~$4$}, \href{https://www.imo.universite-paris-saclay.fr/~jean-louis.colliot-thelene/CTSkorRequiv.pdf}{Duke Math. J. \textbf{54} (1987), no.~2, 671--677}.

\bibitem[CTSk21]{CTSk21}
J.-L. Colliot-Th\'el\`ene and A.~N. Skorobogatov,
\emph{The Brauer--Grothendieck group}, Ergebnisse der Mathematik und ihrer Grenzgebiete, 3. Folge, vol.~71,
Springer, Cham, 2021.

\bibitem[Dol82]{Dol82}
I.~V. Dolgachev, \emph{Weighted projective varieties}, in Group Actions and Vector Fields (Vancouver, B.C., 1981), Lecture Notes in Math. \textbf{956}, Springer, Berlin, 1982, 34--71.

\bibitem[Dol12]{Dol12}
I.~V. Dolgachev, \emph{Classical algebraic geometry: a modern view}, Cambridge University Press, Cambridge, 2012.

\bibitem[GS06]{GS06}
P. Gille and T. Szamuely,
\emph{Central simple algebras and Galois cohomology},
Cambridge Studies in Advanced Mathematics, vol.~101,
Cambridge University Press, Cambridge, 2006.

\bibitem[Har77]{Har77}
R. Hartshorne, \emph{Algebraic geometry}, Graduate Texts in Mathematics, vol.~52, Springer-Verlag, New York, 1977.

\bibitem[KSH26]{KSH26}
D. Kanevsky, J. Salazar and M. Harvey, \emph{$R$-equivalence on cubic surfaces I: existing cases with non-trivial universal equivalence}, \href{https://arxiv.org/abs/2603.19215}{arXiv:2603.19215}, 2026.

\bibitem[Kol99]{Kol99}
J. Kollár, \emph{Rationally connected varieties over local fields}, Ann. of Math. (2) \textbf{150} (1999), no.~1, 357--367.

\bibitem[Kol04]{Kol04}
J. Kollár, \emph{Specialization of zero cycles}, \href{https://doi.org/10.2977/PRIMS/1145475489}{Publ. Res. Inst. Math. Sci. \textbf{40} (2004), no.~3, 689--708.}

\bibitem[KM17]{KM17}
J. Kollár and M. Mella, \emph{Quadratic families of elliptic curves and unirationality of degree $1$ conic bundles}, \href{https://doi.org/10.1353/ajm.2017.0024}{Amer. J. Math. \textbf{139} (2017), no.~4, 915--936.}

\bibitem[Lam05]{Lam05}
T.~Y. Lam, \emph{Introduction to quadratic forms over fields}, Graduate Studies in Mathematics, vol.~67, American Mathematical Society, Providence, RI, 2005.

\bibitem[LN97]{LN97}
R. Lidl and H. Niederreiter, \emph{Finite fields}, second edition, Encyclopedia of Mathematics and its Applications, vol.~20, Cambridge University Press, Cambridge, 1997.

\bibitem[Man86]{Man86}
Yu.~I. Manin, \emph{Cubic forms. Algebra, geometry, arithmetic}, second edition, North-Holland Mathematical Library \textbf{4}, North-Holland, Amsterdam, 1986.

\bibitem[Mer08]{Mer08}
A. Merkurjev,
\emph{Unramified elements in cycle modules},
J. Lond. Math. Soc. (2) \textbf{78} (2008), no.~1, 51--64.

\bibitem[Pir12]{Pir12}
A. Pirutka,
\emph{$R$-\'equivalence sur les familles de vari\'et\'es
rationnelles et m\'ethode de la descente},
J. Th\'eor. Nombres Bordeaux \textbf{24} (2012), no.~2, 461--473.

\bibitem[Poo17]{Poo17}
B. Poonen, \emph{Rational points on varieties}, Graduate Studies in Mathematics, vol.~186, American Mathematical Society, Providence, RI, 2017.

\bibitem[STZ]{STZ-supp}
F. Scavia, Yu. Tschinkel and Zh. Zhang, \emph{Stably irrational universal torsors over geometrically rational surfaces}, \href{https://github.com/zhijiazhangz/zhijiazhangz.github.io/tree/main/universal-torsors-lean}{LEAN verification}, 2026.

\bibitem[Ser79]{Ser79}
J.-P. Serre, \emph{Local fields}, Graduate Texts in Mathematics, vol.~67, Springer-Verlag, New York, 1979.

\bibitem[Sil09]{Sil09}
J.~H. Silverman, \emph{The arithmetic of elliptic curves}, second edition, Graduate Texts in Math. \textbf{106}, Springer, Dordrecht, 2009.

\bibitem[Sko01]{Sko01}
A.~N. Skorobogatov, \emph{Torsors and rational points}, Cambridge Tracts in Mathematics, vol.~144, Cambridge University Press, Cambridge, 2001.

\bibitem[Stacks]{Stacks}
The Stacks Project Authors, \emph{The Stacks Project}, \url{https://stacks.math.columbia.edu}.

\bibitem[TZ26]{TZ26}
Yu. Tschinkel and Zh. Zhang, \emph{Universal torsors over quartic del Pezzo surfaces and stable rationality}, \href{https://arxiv.org/abs/2608.20029}{arXiv:2608.20029}, 2026.

\bibitem[Vosk98]{Vosk98}
V.~E. Voskresenskii, \emph{Algebraic groups and their birational invariants}, Translations of Mathematical Monographs, vol.~179, American Mathematical Society, Providence, RI, 1998.

\bibitem[Wit22]{Wit22}
O. Wittenberg, \emph{Some aspects of rational points and rational curves}, \href{https://doi.org/10.4171/ICM2022/133}{Proc. Int. Cong. Math. 2022, Vol.~3}, EMS Press, Berlin, 2346--2368.

\end{thebibliography}
\end{document}